\documentclass[12pt]{amsart}

\usepackage{amsmath}
\usepackage{amssymb}
\usepackage{latexsym}
\usepackage{graphicx} 
\usepackage{mathrsfs}
\usepackage{mathtools}
\usepackage{amsthm}
\usepackage{tikz}
\usetikzlibrary{cd}
\allowdisplaybreaks[4]

\usepackage[colorlinks,citecolor=blue,linkcolor=blue,linktocpage,unicode]{hyperref}

\numberwithin{equation}{section}
\numberwithin{figure}{section}

\newtheorem{thm}{Theorem}[section]
\newtheorem{prop}[thm]{Proposition}
\newtheorem{lemma}[thm]{Lemma}
\newtheorem{cor}[thm]{Corollary}

\theoremstyle{definition}
\newtheorem{example}[thm]{Example}
\newtheorem{defin}[thm]{Definition}
\newtheorem{remark}[thm]{Remark}

\DeclareMathOperator{\good}{Good}
\DeclareMathOperator{\id}{id}

\title[On the parity agreement for symmetric quandles]{On the parity agreement for symmetric quandles}
\date{\today}

\author{Kentaro Yamaguchi}
\address{Research Institute for Mathematical Sciences, Kyoto University, Kyoto 606-8502, Japan}
\email{c201596e@alm.icu.ac.jp}

\begin{document}
\begin{abstract}
We investigate the group generated by good involutions on a quandle.
As an application, we show that if a quandle admits a fixed-point-free good involution, then both its two-number and quandle Euler characteristic are even, provided they are finite.
In particular, the parity agreement holds for every connected quandle admitting a nontrivial good involution, provided these invariants are finite.
This also yields an obstruction to the existence of nontrivial good involutions in terms of these invariants.
\end{abstract}

\maketitle


\section{Introduction}
\label{sec: introduction}

A \emph{quandle} \cite{MR638121,MR672410} was first introduced in knot theory and now appears in a wide range of mathematics.
One typical example is its interaction with the theory of symmetric spaces.
Kai and Tamaru \cite{MR4960498} introduced the notion of \emph{quandle Euler characteristics} $\chi^{\mathrm{qdle}}(X,s)$ of a quandle $(X,s)$ and showed that they coincide with topological Euler characteristics for compact connected Riemannian symmetric spaces.
Kai, Kubo, and Tamaru \cite{KKT2609} introduced the notion of \emph{two-numbers} $\#_{2}(X,s)$ of a quandle and established a quandle analogue of the Chen--Nagano theory \cite{MR946443}.
In this context, the coincidence in parity between $\#_{2}(X,s)$ and $\chi^{\mathrm{qdle}}(X,s)$, which is referred to as the \emph{parity agreement}, is one of the central problems.

A \emph{symmetric quandle} \cite{MR2657689} is a quandle equipped with a \emph{good involution} \cite{MR2371714}, originally introduced as a powerful tool for studying unoriented or non-orientable knots.
The main purpose of this paper is to incorporate symmetric quandles into the study of two-numbers and Euler characteristics of quandles.
In particular, the parity agreement holds for quandles that admit a fixed-point-free good involution, as well as for connected quandles that admit a good involution other than the identity map.

To investigate two-numbers and quandle Euler characteristics, we introduce the group $\operatorname{GI}(X,s)$ generated by good involutions on a quandle $(X,s)$.
By examining the natural action of $\operatorname{GI}(X,s)$ on $X$, we obtain the following (see Proposition~\ref{prop: orbit decomposition}):

\begin{prop}
Let $(X,s)$ be a quandle admitting a good involution. 
For every subgroup $\operatorname{GI}^{\prime}(X,s)$ of $\operatorname{GI}(X,s)$, the following hold:
\begin{enumerate}
    \item For every maximal antipodal subset $A$ of $(X,s)$, the action of $\operatorname{GI}^{\prime}(X,s)$ on $X$ induces an action on $A$.
    \item For every $g \in \operatorname{Dis}(X,s)$, the action of $\operatorname{GI}^{\prime}(X,s)$ on $X$ induces an action on the fixed point set $\operatorname{Fix}(g)$, where $\operatorname{Dis}(X,s)$ denotes the displacement group of $(X,s)$.
\end{enumerate} 
\end{prop}

Consequently, we obtain orbit decompositions of each maximal antipodal subset and of $\operatorname{Fix}(g)$ for each $g \in \operatorname{Dis}(X,s)$.
By analyzing these orbits, we establish the following theorem (see Theorem~\ref{thm: fixed point free imply parity}):

\begin{thm}
Suppose that both $\#_{2}(X,s)$ and $\chi^{\mathrm{qdle}}(X,s)$ are finite and that a quandle $(X,s)$ admits a good involution. 
If there exists $\rho \in \good(X,s)$ such that $\operatorname{Fix}(\rho) = \emptyset$, then 
\begin{equation*}
    \#_{2}(X,s) \equiv \chi^{\mathrm{qdle}}(X,s) \equiv 0 \pmod 2.
\end{equation*}
In particular, $(X,s)$ satisfies the parity agreement.
\end{thm}

A \emph{symmetric double of a quandle} \cite[Example~2.2]{MR2371714} (see also \cite[Section~4.1]{Oshiro2010}) provides an elementary example of a quandle admitting a good involution other than the identity map (see Example~\ref{eg: symmetric double}).

Furthermore, if a quandle $(X,s)$ is (algebraically) connected, then for every $\rho \in \good(X,s)$ we have either $\operatorname{Fix}(\rho) = \emptyset$ or $\operatorname{Fix}(\rho) = X$ (see Lemma~\ref{lem: connected imply fixed point free}).
This yields the following result (see Corollary~\ref{cor: connected imply parity}):

\begin{thm}
Suppose that both $\#_{2}(X,s)$ and $\chi^{\mathrm{qdle}}(X,s)$ are finite and that a quandle $(X,s)$ is connected.
If there exists $\rho \in \good(X,s) \setminus \{\operatorname{id}_{X}\}$, then  
\begin{equation*}
    \#_{2}(X,s) \equiv \chi^{\mathrm{qdle}}(X,s) \equiv 0 \pmod 2.
\end{equation*}
In particular, $(X,s)$ satisfies the parity agreement.
\end{thm}

In particular, the parity agreement holds for all connected noninvolutory symmetric quandles.
Moreover, these results yield an obstruction to the existence of nontrivial good involutions in terms of two-numbers or quandle Euler characteristics (see Corollary~\ref{cor: obstruction}).

Since there exist symmetric spaces that admit good involutions other than the identity map (see Example~\ref{eg: symmetric space}), our results partly provide a conceptual understanding of the underlying mechanism of the parity agreement for symmetric spaces.

\section{Quandles and good involutions} \label{sec: quandle and good involutions}

\begin{defin}[{\cite{MR638121,MR672410}}]\label{def: quandle}
A \emph{quandle} is a set $X$ equipped with a map $s \colon X \to \operatorname{Map}(X,X); x \mapsto s_{x}$ satisfying:
\begin{enumerate}
    \item $s_{x}(x) = x$ for all $x \in X$,
    \item the map $s_{y}\colon X \to X$ is bijective for all $y \in X$,
    \item $s_{x}\circ s_{y} = s_{s_{x}(y)}\circ s_{x}$ for all $x,y \in X$. 
\end{enumerate}
\end{defin}
The map $s_{x}$ is called the \emph{point symmetry} at $x \in X$.
Symmetric spaces are typical examples of quandles.

Several notions appearing in group theory can be defined analogously in quandle theory.
For example, the \emph{inner automorphism group} $\operatorname{Inn}(X,s)$ of a quandle $(X,s)$ is the subgroup of the automorphism group $\operatorname{Aut}(X,s)$ generated by $\{s_{x} \mid x \in X\}$.
The \emph{displacement group} (or \emph{transvection group}) $\operatorname{Dis}(X,s)$ of a quandle $(X,s)$ is the subgroup of $\operatorname{Aut}(X,s)$ generated by $\{s_{x} \circ s_{y}^{-1} \mid x,y \in X\}$.

We provide some important classes of quandles.
\begin{defin}
Let $(X,s)$ be a quandle.
\begin{enumerate}
    \item $(X,s)$ is a \emph{trivial quandle} if $s_{x} = \operatorname{id}_{X}$ for every $x \in X$.
    \item $(X,s)$ is \emph{involutory} or a \emph{kei} (cf.~\cite{MR21002}) if $s_{x} = s_{x}^{-1}$ for all $x \in X$.
    \item $(X,s)$ is \emph{homogeneous} if the automorphism group $\operatorname{Aut}(X,s)$ acts transitively on $X$.
    \item $(X,s)$ is (\emph{algebraically}) \emph{connected} if the inner automorphism group $\operatorname{Inn}(X,s)$ acts transitively on $X$.
\end{enumerate}
\end{defin}

By the definition of symmetric spaces, symmetric spaces are involutory quandles.

\begin{defin}[{\cite{MR2371714,MR2657689}}]\label{def: good involutions}
Let $(X,s)$ be a quandle. 
An involution $\rho \colon X \to X$ is a \emph{good involution} if it satisfies the following conditions:
\begin{enumerate}
    \item $\rho \circ s_{x} = s_{x}\circ \rho$ for all $x \in X$,
    \item $s_{\rho(x)} = s_{x}^{-1}$ for all $x \in X$.
\end{enumerate}
A \emph{symmetric quandle} is a quandle $(X,s)$ equipped with a good involution $\rho$ on $(X,s)$.
The set of good involutions on $(X,s)$ is denoted by $\good(X,s)$.
\end{defin}

The following are some known examples of symmetric quandles.

\begin{example}[{\cite[Proposition~3.1]{MR2657689}}]
    A quandle $(X,s)$ is a trivial quandle if and only if 
    every involution on $X$ is a good involution on the quandle $(X,s)$, i.e. $\good(X,s) = \operatorname{Inv}(X)$, where $\operatorname{Inv}(X)$ denotes the set of all involutions on $X$. 
\end{example}

\begin{example}[{\cite[Proposition~3.4]{MR2657689}}]
    A quandle $(X,s)$ is an involutory quandle if and only if the identity map on $X$ is a good involution on $(X,s)$, i.e. $\id_{X} \in \good(X,s)$. 
\end{example}

\begin{remark}
Even involutory quandles can admit a good involution that is not the identity map.
\end{remark}

\section{The Chen--Nagano theory for quandles}
From the viewpoint of symmetric spaces, 
Kai, Kubo and Tamaru \cite{KKT2609} established a quandle analogue of the Chen--Nagano theory with particular interest in \emph{Euler characteristics} and \emph{two-numbers}.
We summarize the terminologies here.

Kai and Tamaru \cite{MR4960498} introduced a quandle analogue of Euler characteristics of compact connected Riemannian symmetric spaces.

\begin{defin}[{\cite[Definition~1.2]{MR4960498}}]
Let $(X,s)$ be a quandle. The \emph{quandle Euler characteristic} $\chi^{\mathrm{qdle}}(X,s)$ is defined by 
\begin{equation*}
    \chi^{\mathrm{qdle}}(X,s) \coloneqq \inf \{\# \operatorname{Fix}(g) \mid g \in \operatorname{Dis}(X,s) \},
\end{equation*}
where $\operatorname{Fix}(g)$ denotes the set of fixed points of the action of $g$ on $X$.
\end{defin}

Kai and Tamaru proved that for a compact connected Riemannian symmetric space, the quandle Euler characteristic is equal to the topological Euler characteristic (see \cite[Theorem~1.3]{MR4960498}).

To give the definition of \emph{two-numbers}, we need the notion of \emph{antipodal subsets}, which were introduced by Kubo, Nagashiki, Okuda and Tamaru in \cite{MR4410185}.

\begin{defin}[{\cite[Definition~1.2]{MR4410185}}]
Let $(X,s)$ be a quandle. 
A subset $A$ of $X$ is an \emph{antipodal subset} if $s_{y}(x) = x$ and $s_{x}(y) = y$ for all $x,y \in A$.
\end{defin}

An antipodal subset is a subquandle whose induced quandle structure coincides with that of a trivial quandle.
We call an antipodal subset a \emph{maximal antipodal subset} if it is not properly contained in any other antipodal subset.
The two-number reflects the maximal cardinality of such subquandles.

\begin{defin}[{\cite[Definition~2.1]{KKT2609}}]
Let $(X,s)$ be a quandle.
The \emph{two-number} of $(X,s)$ is defined by 
\begin{equation*}
    \#_{2}(X,s) \coloneqq \sup \{\# A \mid A \subset X \text{ is antipodal}\}.
\end{equation*}
\end{defin}

Kai, Kubo and Tamaru \cite{KKT2609} introduced a quandle analogue of the \emph{Chen--Nagano inequality} and the \emph{parity agreement}.

\begin{defin}[{\cite[Definition~1.2]{KKT2609}}]
Let $(X,s)$ be a quandle. We say that $(X,s)$ satisfies 
\begin{enumerate}
    \item the \emph{Chen--Nagano-type inequality} if 
        \begin{equation*}
            \#_{2}(X,s) \geq \chi^{\mathrm{qdle}}(X,s);
        \end{equation*}
    \item the \emph{parity agreement} if 
        \begin{equation*}
            \#_{2}(X,s) \equiv \chi^{\mathrm{qdle}}(X,s) \pmod 2.
        \end{equation*}
\end{enumerate}
\end{defin}

The original Chen--Nagano inequality holds for compact connected Riemannian symmetric spaces \cite{MR946443}.
The original parity agreement is referred to as the \emph{Chen--Nagano conjecture}, which has been verified only through the classification of compact connected irreducible Riemannian symmetric spaces.

In \cite{KKT2609}, they provide examples of quandles that satisfy the Chen--Nagano inequality and/or parity agreement, and they posed a question to find a condition for a quandle to satisfy the Chen--Nagano-type inequality or the parity agreement (see \cite[Problem~4.7]{KKT2609}).

\section{The group generated by good involutions}

In this section, we introduce the group $\operatorname{GI}(X,s)$ generated by good involutions on a quandle $(X,s)$ and consider a natural action of (a subgroup of) $\operatorname{GI}(X,s)$ on $(X,s)$.

\begin{defin}
Suppose that a quandle $(X,s)$ admits a good involution.
We define the group generated by good involutions on $(X,s)$, which is denoted by $\operatorname{GI}(X,s)\coloneqq \langle \good (X,s) \rangle$.
\end{defin}

The following is immediate from \cite[Proposition~3.4]{MR2657689}.

\begin{lemma}
Suppose that a quandle $(X,s)$ admits a good involution.
$(X,s)$ is an involutory quandle if and only if the group $\operatorname{GI}(X,s)$ is a subgroup of the automorphism group $\operatorname{Aut}(X,s)$.
\end{lemma}

We may define an action of $\operatorname{GI}(X,s)$ on $X$.

\begin{defin}
Suppose that a quandle $(X,s)$ admits a good involution. 
We define a left action of $\operatorname{GI}(X,s)$ on $X$ by $(\sigma, x) \mapsto \sigma(x)$.
\end{defin}

This action naturally gives rise to the orbit decomposition of $X$.
The following statements generalize an observation by Taniguchi in \cite{QSS}.

\begin{prop} \label{prop: antipodal}
Suppose that a quandle $(X,s)$ admits a good involution. 
For every subgroup $\operatorname{GI}^{\prime}(X,s)$ of $\operatorname{GI}(X,s)$ and every $x \in X$, the orbit $\operatorname{GI}^{\prime}(X,s)\cdot x \coloneqq \{\sigma(x) \mid \sigma \in \operatorname{GI}^{\prime}(X,s)\}$ is an antipodal subset of $(X,s)$. 
\end{prop}
\begin{proof}
Since any singleton set is trivially antipodal, we may assume that $\operatorname{GI}^{\prime}(X,s)\cdot x \neq \{x\}$.

For every $y \in \operatorname{GI}^{\prime}(X,s)\cdot x \setminus \{x\}$, there exist $\rho_{1},\ldots,\rho_{i} \in \good(X,s)$ such that $y = (\rho_{i}\circ \cdots \circ \rho_{1})(x)$.
Thus, we have 
\begin{align*}
    s_{x}(y) &= s_{x} \circ (\rho_{i}\circ \cdots \circ \rho_{1})(x) \\
    &= (\rho_{i} \circ \cdots \circ \rho_{1}) \circ s_{x} (x) \\
    &= (\rho_{i}\circ \cdots \circ \rho_{1})(x) \\
    &= y.
\end{align*}
Similarly,
\begin{align*}
    s_{y}(x) 
    &= s_{(\rho_{i}\circ \cdots \circ \rho_{1})(x)} (x)\\
    &= s_{(\rho_{i-1}\circ \cdots \circ \rho_{1})(x)}^{-1} (x)\\
    &= \begin{cases*}
        s_{x}(x) &if $i$ is even,\\
        s_{x}^{-1}(x) &if $i$ is odd
    \end{cases*} \\
    &= x.
\end{align*}

For every $z \in \operatorname{GI}^{\prime}(X,s)\cdot x \setminus \{x\}$, there exist $\rho'_{1},\ldots,\rho'_{j} \in \good(X,s)$ such that $z = (\rho'_{j}\circ \cdots \circ \rho'_{1})(x)$.
Thus, we have 
\begin{align*}
    s_{z}(y) &= s_{(\rho'_{j}\circ \cdots \circ \rho'_{1})(x)}\circ(\rho_{i}\circ \cdots \circ \rho_{1})(x) \\
    &= (\rho_{i}\circ \cdots \circ \rho_{1}) \circ s_{(\rho'_{j}\circ \cdots \circ \rho'_{1})(x)}(x) \\
    &= (\rho_{i}\circ \cdots \circ \rho_{1})(x) \\
    &= y.
\end{align*}
Similarly, we have $s_{y}(z) = z$.

Therefore, the orbit $\operatorname{GI}^{\prime}(X,s)\cdot x$ is an antipodal subset.
\end{proof}

\begin{prop}\label{prop: antipodal orbit is antipodal}
Suppose that a quandle $(X,s)$ admits a good involution. 
Let $A$ be an antipodal subset of $(X,s)$.
For every subgroup $\operatorname{GI}^{\prime}(X,s)$ of $\operatorname{GI}(X,s)$, $\bigsqcup_{x \in A} \operatorname{GI}^{\prime}(X,s)\cdot x$ is an antipodal subset of $(X,s)$. 
\end{prop}
\begin{proof}
Since any singleton set is trivially antipodal and by Proposition~\ref{prop: antipodal}, we may assume that $A$ is not a singleton set.

Fix $x,x' \in A$. For every $y' \in \operatorname{GI}^{\prime}(X,s)\cdot x'\setminus \{x'\}$, there exist $\rho'_{1},\ldots,\rho'_{j} \in \good(X,s)$ such that $y' = (\rho'_{j} \circ \cdots \circ \rho'_{1})(x')$.
We have 
\begin{align*}
    s_{x}(y') &= s_{x}\circ (\rho'_{j} \circ \cdots \circ \rho'_{1})(x') = (\rho'_{j} \circ \cdots \circ \rho'_{1}) \circ s_{x}(x') = y', \\
    s_{y'}(x) &= s_{(\rho'_{j} \circ \cdots \circ \rho'_{1})(x')}(x) = s_{x'}^{\pm 1}(x) = x.
\end{align*}
Thus, $\{x\} \cup (\operatorname{GI}^{\prime}(X,s)\cdot x')$ is an antipodal subset of $(X,s)$.

Similarly, for every $y \in \operatorname{GI}^{\prime}(X,s)\cdot x \setminus \{x\}$, we have $s_{y}(y') = y'$ and $s_{y'}(y) = y$, which yields that the set $(\operatorname{GI}^{\prime}(X,s)\cdot x) \sqcup (\operatorname{GI}^{\prime}(X,s)\cdot x')$ is an antipodal subset for every $x,x' \in A$. Therefore, we have the desired result.
\end{proof}

Proposition~\ref{prop: antipodal orbit is antipodal} yields the characterization of trivial quandles in terms of the action of $\operatorname{GI}(X,s)$.
\begin{prop}
Suppose that a quandle $(X,s)$ admits a good involution. 
$(X,s)$ is a trivial quandle if and only if there exists a subgroup $\operatorname{GI}^{\prime}(X,s)$ of $\operatorname{GI}(X,s)$ such that the set of representatives of $\operatorname{GI}^{\prime}(X,s)$-orbits is an antipodal subset.
\end{prop}
\begin{proof}
Suppose that $(X,s)$ is a trivial quandle. Then the set of representatives of the orbits of the action of the trivial group on $(X,s)$ is an antipodal subset.

Conversely, let us suppose that there exists a subgroup $\operatorname{GI}^{\prime}(X,s)$ of $\operatorname{GI}(X,s)$ such that the set of representatives of the $\operatorname{GI}^{\prime}(X,s)$-orbits is an antipodal subset of $(X,s)$.
Then by Proposition~\ref{prop: antipodal orbit is antipodal}, $(X,s)$ itself is an antipodal subset, i.e. $(X,s)$ is a trivial quandle.
\end{proof}

This proposition implies that if a quandle $(X,s)$ is not a trivial quandle, then no subgroup of $\operatorname{GI}(X,s)$ acts transitively on $(X,s)$.

\begin{prop}\label{prop: orbit decomposition}
Suppose that a quandle $(X,s)$ admits a good involution. 
For every subgroup $\operatorname{GI}^{\prime}(X,s)$ of $\operatorname{GI}(X,s)$, we have the following:
\begin{enumerate}
    \item For every maximal antipodal subset $A$ of $(X,s)$, 
    the action of $\operatorname{GI}^{\prime}(X,s)$ on $X$ induces an action on $A$, i.e. 
    we have the orbit decomposition 
        \begin{equation*}
            A = \bigsqcup_{x}\operatorname{GI}^{\prime}(X,s)\cdot x.
        \end{equation*}
    \item For every $g \in \operatorname{Dis}(X,s)$, 
    the action of $\operatorname{GI}^{\prime}(X,s)$ on $X$ induces an action on $\operatorname{Fix}(g)$, i.e. 
    we have the orbit decomposition
        \begin{equation*}
            \operatorname{Fix}(g) = \bigsqcup_{x}\operatorname{GI}^{\prime}(X,s)\cdot x.
        \end{equation*}
\end{enumerate}
\end{prop}
\begin{proof}
We prove (1).
Let $A$ be a maximal antipodal subset of $(X,s)$.
For every $x \in A$ and every $\sigma \in \operatorname{GI}^{\prime}(X,s)$, we show that $\sigma(x) \in A$.

For all $y \in A$, we have 
\begin{equation*}
    s_{\sigma(x)}(y) = s_{x}^{\pm 1}(y) = y, \;
    s_{y}(\sigma(x)) = s_{y} \circ \sigma (x) = \sigma \circ s_{y}(x) = \sigma(x).
\end{equation*}
Thus, $A \cup \{\sigma(x)\}$ is an antipodal subset.
By the maximality of $A$, we have $\sigma(x) \in A$, i.e. the action of $\operatorname{GI}^{\prime}(X,s)$ on $X$ induces an action on $A$.

We prove (2).
Let $g \in \operatorname{Dis}(X,s)$.
For every $x \in \operatorname{Fix}(g)$ and every $\sigma \in \operatorname{GI}^{\prime}(X,s)$, we show that $\sigma(x) \in \operatorname{Fix}(g)$.

For every $g \in \operatorname{Dis}(X,s)$, there exist $y_{1},\ldots,y_{n},z_{1},\ldots,z_{n} \in X$ such that 
\begin{equation*}
    g = s_{y_{n}} \circ s_{z_{n}}^{-1} \circ \cdots \circ s_{y_{1}} \circ s_{z_{1}}^{-1}.
\end{equation*}
We have 
\begin{align*}
    g(\sigma(x))
    &=
    (s_{y_{n}} \circ s_{z_{n}}^{-1} \circ \cdots \circ s_{y_{1}} \circ s_{z_{1}}^{-1}) \circ \sigma (x)\\
    &=
    \sigma \circ (s_{y_{n}} \circ s_{z_{n}}^{-1} \circ \cdots \circ s_{y_{1}} \circ s_{z_{1}}^{-1}) (x)\\
    &=
    \sigma \circ g(x) \\
    &=
    \sigma(x).
\end{align*}
Thus, $\sigma(x) \in \operatorname{Fix}(g)$, i.e. the action of $\operatorname{GI}^{\prime}(X,s)$ on $X$ induces an action on $\operatorname{Fix}(g)$.
\end{proof}

\begin{cor}
Suppose that a quandle $(X,s)$ admits a good involution. 
If there exist a subgroup $\operatorname{GI}^{\prime}(X,s)$ of $\operatorname{GI}(X,s)$ and $g \in \operatorname{Dis}(X,s)$ such that the set of representatives of $\operatorname{GI}^{\prime}(X,s)$-orbits on $\operatorname{Fix}(g)$ is an antipodal subset of $(X,s)$, then the quandle $(X,s)$ satisfies the Chen--Nagano-type inequality.
\end{cor}
\begin{proof}
By the assumption, there exists $A \subset \operatorname{Fix}(g)$ such that $A$ is an antipodal subset of $(X,s)$ and $\operatorname{Fix}(g) = \bigsqcup_{x \in A}\operatorname{GI}^{\prime}(X,s)\cdot x$.
By Proposition~\ref{prop: antipodal orbit is antipodal}, it follows that $\operatorname{Fix}(g)$ is an antipodal subset as well, which yields that 
\begin{equation*}
    \chi^{\mathrm{qdle}}(X,s) \leq \# \operatorname{Fix}(g) = \# \bigsqcup_{x \in A}\operatorname{GI}^{\prime}(X,s)\cdot x \leq \#_{2}(X,s).
\end{equation*}
Therefore, $(X,s)$ satisfies the Chen--Nagano-type inequality.
\end{proof}

Although the assumption of the above corollary seems to be technical, the following might provide a nontrivial estimate for the two-number when $\operatorname{GI}(X,s)$ is nontrivial.
\begin{prop}
If $\#_{2}(X,s)$ is finite for a quandle $(X,s)$ admitting a good involution, then we have the following equality:
\begin{equation}\label{eq: antipodal orbit}
    \#_{2}(X,s) = \sup \left\{\# \left( \bigsqcup_{x \in A} \operatorname{GI}(X,s)\cdot x\right) \; \middle| \; A \mathrm{: maximal \; antipodal} \right\}.
\end{equation}
\end{prop}
\begin{proof}
By Proposition~\ref{prop: antipodal orbit is antipodal}, it follows that 
\begin{equation*}
    \#_{2}(X,s) \geq \sup \left\{\# \left( \bigsqcup_{x \in A} \operatorname{GI}(X,s)\cdot x\right) \; \middle| \; A \mathrm{: maximal \; antipodal} \right\}.
\end{equation*}

Let $B$ be an antipodal subset of $(X,s)$.
By Zorn's lemma, there exists a maximal antipodal subset $A'$ such that $B \subset A'$.
By Proposition~\ref{prop: orbit decomposition}, it follows that the set $R_{A'}$ of representatives for the $\operatorname{GI}(X,s)$ action on $A'$ is an antipodal subset of $(X,s)$.
By Zorn's lemma, there exists a maximal antipodal subset $R$ such that $R_{A'} \subset R$. These yield that 
\begin{equation*}
    \# B 
    \leq
    \# A'
    = 
    \# \left( \bigsqcup_{x \in R_{A'}} \operatorname{GI}(X,s)\cdot x\right)
    \leq 
    \# \left( \bigsqcup_{x \in R} \operatorname{GI}(X,s)\cdot x\right).
\end{equation*}
By taking the supremum among antipodal subsets $B$ of $(X,s)$, we obtain 
\begin{equation*}
    \#_{2}(X,s) \leq \sup \left\{\# \left( \bigsqcup_{x \in A} \operatorname{GI}(X,s)\cdot x\right) \; \middle| \; A \mathrm{: maximal \; antipodal} \right\}.
\end{equation*}

Therefore, we obtain Equation \eqref{eq: antipodal orbit}.
\end{proof}

\section{The parity agreement}

In this section, we show that an orbit decomposition of a (sub)group generated by certain good involutions on a quandle provides the parity agreement of the quandle Euler characteristic and two-number.

\begin{lemma} \label{lem: fixed point free good involution}
Suppose that a quandle $(X,s)$ admits a good involution. 
If there exists $\rho \in \good(X,s)$ such that $\operatorname{Fix}(\rho) = \emptyset$, then the cardinalities $\# A$ and $\# \operatorname{Fix}(g)$ are even for every maximal antipodal subset $A$ and for all $g \in \operatorname{Dis}(X,s)$ such that $\# A$ and $\# \operatorname{Fix}(g)$ are finite.
\end{lemma}
\begin{proof}
Let $\langle \rho \rangle$ denote the group generated by $\rho$ with $\operatorname{Fix}(\rho) = \emptyset$.
Since $\operatorname{Fix}(\rho) = \emptyset$, it follows that every orbit of the $\langle \rho \rangle$-action has even cardinality.
By Proposition~\ref{prop: orbit decomposition}, we have the desired results.
\end{proof}

\begin{thm}\label{thm: fixed point free imply parity}
Suppose that both $\#_{2}(X,s)$ and $\chi^{\mathrm{qdle}}(X,s)$ are finite and that a quandle $(X,s)$ admits a good involution. 
If there exists $\rho \in \good(X,s)$ such that $\operatorname{Fix}(\rho) = \emptyset$, then 
\begin{equation*}
    \#_{2}(X,s) \equiv \chi^{\mathrm{qdle}}(X,s) \equiv 0 \pmod 2.
\end{equation*}
In particular, $(X,s)$ satisfies the parity agreement.
\end{thm}
\begin{proof}
If $\#_{2}(X,s)$ is finite, then for every maximal antipodal subset $A$, we have $\# A \leq \#_{2}(X,s) < \infty$.
By Lemma~\ref{lem: fixed point free good involution}, if there exists $\rho \in \good(X,s)$ such that $\operatorname{Fix}(\rho) = \emptyset$, then the cardinality $\# A$ is even for every maximal antipodal subset $A$.

Since the two-number $\#_{2}(X,s)$ is the supremum of the cardinality of antipodal subsets, it follows that $\#_{2}(X,s)$ is even.

If $\chi^{\mathrm{qdle}}(X,s)$ is finite, then there exists $g \in \operatorname{Dis}(X,s)$ such that $\# \operatorname{Fix}(g)$ is finite.
By Lemma~\ref{lem: fixed point free good involution}, if there exists $\rho \in \good(X,s)$ such that $\operatorname{Fix}(\rho) = \emptyset$, then the cardinality $\# \operatorname{Fix}(g)$ is even for every $g \in \operatorname{Dis}(X,s)$ such that $\# \operatorname{Fix}(g)$ is finite.

Since the quandle Euler characteristic $\chi^{\mathrm{qdle}}(X,s)$ is the infimum of the cardinality of $\operatorname{Fix}(g)$ among $g \in \operatorname{Dis}(X,s)$, it follows that $\chi^{\mathrm{qdle}}(X,s)$ is even.
\end{proof}

The existence of $\rho \in \good(X,s)$ such that $\operatorname{Fix}(\rho) = \emptyset$ is not a technical assumption.
Here, we provide an example.
\begin{example}[{\cite[Example~2.2]{MR2371714}}]\label{eg: symmetric double}
Let $(X,s)$ be a quandle. Let $D_{X} \coloneqq X \times \{1,-1\}$. We define a binary operation $\star \colon D_{X} \times D_{X} \to D_{X}$ by 
\begin{equation*}
    (x,\epsilon)\star (y,\delta) \coloneqq (s^{\delta}_{y}(x), \epsilon),
\end{equation*}
where $s^{\delta}$ denotes the point symmetry on $X \times \{\delta\}$ induced by $s$.
Then the pair $(D_{X},\star)$ is a quandle. 
We claim that if both the two-number and the quandle Euler characteristic of $(D_{X},\star)$ are finite, then $(D_{X},\star)$ satisfies the parity agreement.
\end{example}
\begin{proof}
We define the map $\rho \colon D_{X} \to D_{X}$ by $\rho(x,\epsilon) \coloneqq (x,-\epsilon)$. 
It is straightforward to see that $\rho$ is a good involution on $(D_{X},\star)$ (see \cite[Lemma~4.3]{Oshiro2010}), and $\operatorname{Fix}(\rho) = \emptyset$.
By Theorem~\ref{thm: fixed point free imply parity}, $(D_{X},\star)$ satisfies the parity agreement.
\end{proof}

Connectedness of quandles serves as a sufficient condition, though a symmetric double of a quandle is not connected.

\begin{lemma}\label{lem: connected imply fixed point free}
If a quandle $(X,s)$ is connected, then for every $\rho \in \good(X,s)$ we have $\operatorname{Fix}(\rho) = \emptyset$ or $\operatorname{Fix}(\rho) = X$.
\end{lemma}
\begin{proof}
By the connectedness of $(X,s)$, for every $x,y \in X$ such that $x \neq y$, there exists $g \in \operatorname{Inn}(X,s)$ such that $x = g(y)$.

By the definition of good involutions, it follows that $\rho(x) = \rho(g(y)) = g\circ \rho(y)$ for every $\rho \in \good(X,s)$.
If $x \in \operatorname{Fix}(\rho)$, then $g(y) = g\circ \rho(y)$. Since $g$ is invertible, it follows that $y = \rho(y)$, i.e. $y \in \operatorname{Fix}(\rho)$.

Therefore, we have $\operatorname{Fix}(\rho) = \emptyset$ or $\operatorname{Fix}(\rho) = X$.
\end{proof}

Since $\operatorname{Fix}(\rho) = X$ if and only if $\rho = \operatorname{id}_{X}$, we obtain the following.

\begin{cor}\label{cor: connected imply parity}
Suppose that both $\#_{2}(X,s)$ and $\chi^{\mathrm{qdle}}(X,s)$ are finite and that a quandle $(X,s)$ is connected.
If there exists $\rho \in \good(X,s) \setminus \{\operatorname{id}_{X}\}$, then  
\begin{equation*}
    \#_{2}(X,s) \equiv \chi^{\mathrm{qdle}}(X,s) \equiv 0 \pmod 2.
\end{equation*}
In particular, $(X,s)$ satisfies the parity agreement.
\end{cor}

In particular, the parity agreement holds for connected noninvolutory symmetric quandles.

By taking the contrapositive of Corollary~\ref{cor: connected imply parity}, we obtain an obstruction to the existence of good involutions in terms of two-numbers or quandle Euler characteristics.

\begin{cor}\label{cor: obstruction}
    If either the two-number $\#_{2}(X,s)$ or the quandle Euler characteristic $\chi^{\mathrm{qdle}}(X,s)$ of a connected quandle $(X,s)$ is odd, then we have $\good(X,s) = \emptyset$ or $\good(X,s) = \{\operatorname{id}_{X}\}$.
\end{cor}

Theorem~\ref{thm: fixed point free imply parity} and Corollary~\ref{cor: connected imply parity} provide a partial answer toward understanding the underlying mechanism of the parity agreement for compact connected Riemannian symmetric spaces (hence connected quandles).
We provide an example of a compact connected Riemannian symmetric space that admits a good involution other than the identity map.

\begin{example}\label{eg: symmetric space}
Suppose $n \geq 1$. Let $S^{n}$ denote the unit $n$-sphere.
The quandle structure of $S^{n}$ is defined by 
\begin{equation*}
    s_{y}(x) \coloneqq 2\langle x,y \rangle y - x,
\end{equation*}
where $\langle-,-\rangle \colon S^n \times S^n \to \mathbb{R}$ is the standard inner product of $\mathbb{R}^{n+1}$.
We define the involution $\rho \colon S^{n} \to S^{n}$ by $\rho(x) = -x$.
We claim that $\rho \neq \operatorname{id}_{S^{n}}$ is a good involution on $(S^{n},s)$ and $\operatorname{Fix}(\rho) = \emptyset$.
\end{example}
\begin{proof}
It is straightforward to see that $\operatorname{Fix}(\rho) = \emptyset$.
We show that $\rho$ is a good involution.
For all $x,y \in S^{n}$, we have 
\begin{equation*}
    s_{y}(\rho(x)) = s_{y}(-x)
    = 2 \langle -x,y \rangle y - (-x)
    = - (2 \langle x,y \rangle y - x)
    = \rho(s_{y}(x)),
\end{equation*}
and 
\begin{equation*}
    s_{\rho(y)}(x) 
    = s_{-y}(x) 
    = 2 \langle x,-y \rangle (-y) - x
    = 2 \langle x,y \rangle y - x
    = s_{y}(x).
\end{equation*}
Since $(S^{n},s)$ is involutory, it follows that $\rho$ is a good involution.
\end{proof}

Example~\ref{eg: symmetric space} implies that $(S^{n},s)$ satisfies the parity agreement (and hence the Chen--Nagano conjecture). 
This implication agrees with the computation of the two-number $\#_{2}(S^{n},s) = 2$ and the quandle Euler characteristic $\chi^{\mathrm{qdle}}(S^{n},s) = \chi^{\mathrm{top}}(S^{n},s) = 1 + (-1)^{n}$.

Note that not all compact connected Riemannian symmetric spaces admit a good involution other than the identity map.
It might be interesting if one can relate the existence of a good involution other than the identity map with the theory of symmetric spaces.
For example, the nonexistence of a nontrivial \emph{pole pair} \cite[Definition~3.1]{MR4410185} in a quandle is equivalent to faithfulness of the quandle, and faithfulness implies that the number of good involutions on the quandle is at most one (see \cite[Proposition 5.1]{T2505}).
Namely, if an involutory quandle does not have a nontrivial pole pair, then the quandle does not have a good involution other than the identity map.

\subsection*{AI use statement}
After the author established the main results, the author queried Google Gemini 4 Hydrogen for an example of a compact connected Riemannian symmetric space admitting a good involution other than the identity map, which led to Example~\ref{eg: symmetric space}.
During the preparation of this work, the author used Google Gemini 4 Hydrogen to assist with language editing and improving the logical clarity of the manuscript. 
The author reviewed and edited the content as necessary and takes full responsibility for the mathematical content.
\bibliographystyle{alpha}
\bibliography{parity}
\end{document}